\documentclass[a4paper,12pt]{amsart}

\usepackage{amssymb,xspace,amscd,yhmath,mathdots,txfonts,
mathrsfs,calligra}

\usepackage[matrix,arrow,curve]{xy}\CompileMatrices

\usepackage{hyperref}

\usepackage{yfonts}[1998/10/03]

\DeclareMathAlphabet{\mathpzc}{OT1}{pzc}{m}{it}

\DeclareMathAlphabet{\mathcalligra}{T1}{calligra}{m}{n}
\DeclareFontShape{T1}{calligra}{m}{n}{<->s*[2.2]callig15}{}

\theoremstyle{plain}

\newtheorem{thm}{Theorem}

\theoremstyle{definition}
\newtheorem{dfn}{Definition}

\DeclareMathAlphabet{\mathpzc}{OT1}{pzc}{m}{it}

\DeclareMathOperator{\R}{{\mathbb{R}}}

\DeclareMathOperator{\Ind}{\mathrm{Int}}

\DeclareMathOperator{\C}{\mathbb{C}}

\newcommand\sfB{\textsf{B}}

\newcommand\CP{\mathbb{CP}}

\newcommand\Ci{\mathcal{C}^\infty}

\newcommand\Jd{\mathrm{J}}

\newcommand\pct{\mathrm{p}}

\newcommand\sfp{\textsf{p}}

\newcommand\stt{\texttt{s}}

\newcommand\rtt{\texttt{r}}
\newcommand\sfS{\textsf{S}}

\newcommand\sfD{\textsf{D}}

\newcommand\sfM{\textsf{M}}
\newcommand\sfN{\textsf{N}}
\newcommand\sfL{\textsf{L}}
\newcommand\sfT{\textsf{T}}
\newcommand\sfH{\textsf{H}}

   \def\DHLhksqrt#1#2{\setbox0=\hbox{$#1\sqrt{#2\,}$}\dimen0=\ht0
     \advance\dimen0-0.2\ht0
     \setbox2=\hbox{\vrule height\ht0 depth -\dimen0}
     {\box0\lower0.4pt\box2}}

\title
{Complex manifolds with $CR$-singular boundaries}
\author[C.D.~Hill]{C. Denson Hill}
\address{C.D.\ Hill:
Department of Mathematics\\ Stony Brook University
\\ Stony Brook, N.Y. 11794 (USA)}
\email{dhill@math.stonybrook.edu}

\author[M.~Nacinovich]{Mauro Nacinovich}
\address{Mauro Nacinovich:
Dipartimento di Matematica\\ II Universit\`a di Roma
``Tor Ver\-ga\-ta''\\ Via della Ricerca Scientifica\\ 00133 Roma
(Italy)}
\email{nacinovi@mat.uniroma2.it}

\date{today}

\subjclass[2000]{Primary: 32O99
Secondary:   32V05,   32V40, 32F10,  53A99}
\keywords{manifolds with boundary, CR and complex structures}

\date{\today}
\begin{document}
\maketitle

\begin{abstract}
We introduce a notion of complex manifold with $\Ci$-smooth generalised
boundary and show that this notion, which generalises concrete and abstract
boundaries previously considered in the literature, applies to very natural examples. 
\end{abstract}

\maketitle
\section*{Introduction} Comlpex manifolds with boundary were considered by
one of the Authors in 
\cite{HILL1988185}. There two types of boundaries were defined. The first, called
\emph{concrete}  required  the coordinate patches 
of the usual definition in \textit{real} differential geometry (see e.g. \cite{Kos})  
being holomorphic. The second more general one, called \emph{abstract}, 
 required  the  holomorphic tangent
bundle being defined up to the boundary.  Our generalised notion is obtained by weakening
this requirement in the definition of abstract boundary,
in a way that was suggested by considering \textit{polar blow-ups} (see \S{2}) of points
of complex manifolds. In \S{3} we show that these polar blow-ups produce
complex manifolds whose $\Ci$-smooth boundaries 
keep some sort of $CR$ structure, but fail being 
abstract boundaries in the sense of \cite{HILL1988185}.

\section{A notion of complex manifold with boundary}
For general notions on $\Ci$-differentiable manifolds with boundary we refer to~\cite{Kos}. 
Here we 
generalise the definition   
of a complex manifold with a $\Ci$-smooth boundary of \cite{HILL1988185}, 
allowing $CR$ singularities at the boundary.
\begin{dfn}\label{d1}
 An $n$-dimensional  \emph{complex manifold with $\Ci$-smooth generalised boundary} is a 
 $\Ci$-smooth manifold, with $\Ci$-smooth boundary, $\sfM$,
 of even real dimension $2n$, 
 on which a smooth complex subbundle $\sfT^{1,0}\sfM$ of rank $n$   of 
 the complexified tangent bundle $\C\!\sfT\sfM$ is assigned, satisfying:
\begin{equation} \label{e1}
 [\Gamma^{\infty}(\Ind(\sfM),\sfT^{1,0}\sfM),\Gamma^{\infty}(\Ind(\sfM),\sfT^{1,0}\sfM)]\,{\subseteq}\,
 \Gamma^{\infty}(\Ind(\sfM),\sfT^{1,0}\sfM)
\end{equation}
 and, setting
 $\sfT^{0,1}\sfM\,{=}\,\overline{\sfT^{1,0}\sfM}$,  
\begin{gather} \label{e2}
 \sfT^{1,0}_{\sfp}\sfM+\sfT^{0,1}_{\sfp}\sfM\,=\, \C\!\sfT\sfM,\quad\forall \sfp\in\Ind(\sfM),\\
 \label{e3}
  \sfT^{1,0}_{\sfp}\sfM+\sfT^{0,1}_{\sfp}\sfM\supseteq\C\!\sfT_{\pct}\partial(\sfM)\quad\forall \sfp\in\partial(\sfM)
\end{gather}\par
Points $\sfp$ of $\partial(\sfM)$ at which 
$
 \sfT^{1,0}_{\sfp}\sfM\cap\sfT^{0,1}_{\sfp}\sfM\neq\{0\}
$
are called \emph{$CR$-singular}.
\end{dfn}
Conditions \eqref{e1} and \eqref{e2} express the fact that, by Newlander-Nirenberg theorem (\cite{NN57}),
$\Ind(\sfM)$ is a complex manifold with the complex
structure defined by 
$\sfT^{1,0}\sfM$. \par
Smooth manifolds with boundary $\sfM$ are often described as  closed subsets
of smooth manifolds without boundary $\hat{\sfM}$, the boundary $\partial(\sfM)$ being a smooth
hypersurface of $\hat{\sfM}$. In \cite{HILL1988185} a piece $\sfN$ of the boundary $\partial(\sfM)$
is called, with respect to the complex structure, \begin{itemize}
\item 
 \emph{concrete} if we can take an $\hat{\sfM}$ which is a complex manifold on an open
neighbourhood of $\sfN$, 
\item  \emph{abstract} if \eqref{e2} holds true also at all points $\sfp$ of $\sfN$.
\end{itemize}
Condition \eqref{e3} is more general than that characterising boundaries which are abstract 
for the complex structure. 
In fact, 
let $\sfM$ be an $n$-dimensional complex manifold with $\Ci$-smooth generalised boundary, as in Definition\,\ref{d1}. 
A  relatively open subset  $\sfN$ 
of $\partial\sfM$ is a $\Ci$-smooth differentiable manifold of real dimneison
$(2n{-}1)$. 
For $\pct\,{\in}\,\sfN$, set  
\begin{equation}
 \sfT^{1,0}_{\pct}\sfN=\C\!\sfT_{\!\pct}\sfN\,{\cap}\,\sfT_{\!\pct}^{1,0} \sfM,\quad
  \sfT^{0,1}_{\pct}\sfN=\C\!\sfT_{\!\pct}\sfN\,{\cap}\,\sfT_{\!\pct}^{0,1} \sfM.
\end{equation}
These vector spaces  have the same  
complex dimension, which is greater or equal to $(n{-}1)$. Let us consider the two possibilities. \par
If $ \sfT^{1,0}_{\pct}\sfN$ has dimension $(n{-}1)$, then there is a complex line $\sfL$
in $\sfT^{1,0}_{\sfp}\sfM$ , which is not contained in
$\C\!\sfT_{\pct}\sfN$. Then \eqref{e3} implies that $\sfT^{1,0}_{\pct}\sfN\,{\cap}\,\sfT^{0,1}_{\pct}\sfN\,{=}\,\{0\}$ 
and therefore, since 
\begin{equation*}
 [\Gamma^{\infty}(\sfN,\sfT^{1,0}\sfN),\Gamma^{\infty}(\sfN,\sfT^{1,0}\sfN)]\subseteq \Gamma^{\infty}(\sfN,\sfT^{1,0}\sfN),
\end{equation*}
an open neighbourhood of $\pct$ in $\sfN$ is a smooth $CR$-hypersurface
and thus part of an \emph{abstract boundary} in the sense of \cite{HILL1988185}. \par
If $ \sfT^{1,0}_{\pct}\sfN$ has dimension $n$, then $\sfT^{1,0}_{\pct}\sfM\,{=}\,\sfT_{\pct}^{1,0}\sfN$
and by \eqref{e3} the intersection $\sfL\,{=}\,\sfT_{\pct}^{1,0}\sfM\,{\cap}\,\sfT_{\pct}^{0,1}\sfM$
is a complex line and $\pct$ is $CR$-singular, according to Definition\,\ref{d1}.
\par 
\section{Polar blow-ups} For a positive integer $m\,{\geq}\,2$, the  closed indefinite cylinder 
\begin{equation}
 \tilde{\R}^{m}_{+}=[0,+\infty)\times\sfS^{m-1}
\end{equation}
is an $m$-dimensional smooth real manifold with boundary, with 
\begin{equation*}
 \partial(\tilde{\R}^{m}_{+})\,{=}\,\{0\}\,{\times}\,\sfS^{m-1}\,{\simeq}\,\sfS^{m-1}\;\;\text{and}\;\;
 \Ind(\tilde{\R}^{m}_{+})\,{=}\,(0,+\infty)\,{\times}\,\sfS^{m-1}\,{\simeq}\,\R^{m}{\setminus}\,0.
\end{equation*}
The \emph{polar coordinate map} 
\begin{equation}
 \tilde{\R}^{m}_{+}\ni(\rtt,y)\to \rtt\,{\cdot}\,y\in\R^{m}
\end{equation}
restricts to a diffeomorphism of $\Ind(\tilde{\R}^{m}_{+})$ onto $\R^{m}{\setminus}\,\{0\}$.\par
 Roughly  speaking, $\tilde{\R}^{m}_{+}$ 
 is obtained from $\R^{m}$ by substituting to
the origin a real  $(m{-}1)$-diemensional sphere. \par
We call $\tilde{\R}^{m}_{+}$ the \emph{polar blow-up} of $\R^{m}$ at the point $0$. 
\par \smallskip
Let $\sfM$ be a smooth  $m$-dimensional  
real manifold with $\Ci$-smooth 
boundary and $\sfp_{0}$  an interior point of $\sfM$.
We can fix an open coordinate neighbourhood  $U\,{\subseteq}\,\Ind(\sfM)$, centred at $\sfp_{0}$, with a smooth 
$x\,{:}\,U\,{\to}\,\R^{m}$ and $x(\sfp_{0})\,{=}\,0$ 
and use the diffeomorphism  
\begin{equation}
 U{\setminus}\{\sfp_{0}\} \ni \sfp \to \left(\|x(\sfp)\|, \frac{x(\sfp)}{\|x(\sfp)\|}\right)\in\Ind(\tilde{\R}^{m})
\end{equation}
to glue $\sfM\,{\setminus}\{\sfp_{0}\}$ with $\tilde{\R}^{n}_{+}$.
We obtain a manifold with $\Ci$-smooth boundary~$\tilde{\sfM}$. The boundary of $\tilde{\sfM}$ is the disjoint union of
the boundary of $\sfM$ and of a piece diffeomorphic to $\sfS^{m-1}$.
We get a natural map 
\begin{equation}
 \piup:\tilde{\sfM}\to\sfM
\end{equation}
that we call the \emph{polar blow-up} of $\sfM$ at $\sfp_{0}$.
\section{The complex case}
We begin by describing  the polar blow-up at the origin of the open unit disk $\sfD\,{=}\,\{z\,{\in}\,\C\,{\mid}\, |z|\,{<}\,1\}$ in $\C$.
In  polar coordinates $(\rtt,\varthetaup)$ we have 
\begin{equation*}
 \sfT^{1,0}\tilde{\sfD}=\langle\Theta\rangle,\quad\text{with}
 \quad \Theta=\frac{\partial}{\partial\varthetaup}-i\rtt\frac{\partial}{\partial\rtt}.
\end{equation*}
The complex structure, in $\Ind(\tilde{\sfD})\,{=}\,(0,1)\,{\times}\,\sfS^{1}$, 
is defined, in the basis $\left(\frac{\partial}{\partial\varthetaup},\frac{\partial}{\partial\rtt}\right)$,
by the matrix $\Jd_{\rtt}\,{=}\,\left( 
\begin{smallmatrix}
 0 & \;{-}\rtt^{-1}\\
 \rtt & \; 0
\end{smallmatrix}\right)$. 
We note that for $\rtt\,{=}\,0$ we have 
 $\sfT_{(0,\varthetaup)}^{1,0}\tilde{\sfD}\,{=}\, \sfT_{(0,\varthetaup)}^{0,1}\tilde{\sfD}$:
 the fibre of $\sfT^{1,0}\tilde{\sfD}$ is the complexification of the real tangent space to
 the boundary $\partial(\tilde{\sfD})\,{\simeq}\,\sfS^{1}$.
\par\smallskip
On the real $2n{-}1)$-dimensional sphere $\sfS^{2n-1}{=}\,\{z\,{\in}\,\C^{n}\,{\mid}\,\|z\|\,{=}\,1\}$
we consider 
the $CR$  contact structure  
$\sfH\sfS^{2n-1}\,{=}\,(\sfT^{1,0}\sfS^{2n-1}{\oplus}\,\sfT^{0,1}\sfS^{2n-1})\,{\cap}\,\sfT\sfS^{2n-1}$.\par
Its Reeb
vector field, whose integral curves are  the fibres of the Hopf fibration $\sfS^{2n-1}\,{\to}\,\CP^{n-1}$,
is 
\begin{equation}\label{e5}
 \frac{\partial}{\partial\varthetaup}={i}{\sum}_{h=1}^{n}\left(z_{h}\frac{\partial}{\partial{z}_{h}}-
 \bar{z}_{h}\frac{\partial}{\partial\bar{z}_{h}}\right).
\end{equation}
\par
We can use this notation to give an explicit description, in \textit{polar coordinates}, of the complex structure of 
the polar blow-up at the origin $\tilde{\sfB}$ of the open ball $\sfB\,{=}\,\{z\,{\in}\,\C^{n}\,{\mid}\,\|z\|\,{<}\,1\}$
in $\C^{n}$, for $n\,{\geq}\,2$. With 
\begin{equation}
\tilde{\sfB}\,{=}\,\big\{(\rtt,\stt)\,{\mid}\,0\,{\leq}\,\rtt\,{<}\,1,\;\stt\,{\in}\,\sfS^{2n-1}\big\},
\end{equation}
we define  $\sfT^{1,0}\tilde{\sfB}$ as the complex fibre bundle with stalks 
\begin{equation}
 \sfT^{1,0}_{(\rtt,\stt)}\tilde{\sfD}=\sfT^{1,0}_{\stt}\oplus\left\langle \frac{\partial}{\partial\varthetaup}-i\rtt\frac{\partial}{\partial\rtt}
 \right\rangle_{\C}.
\end{equation}
\par On $\Ind(\tilde{\sfB})$ this is the complex structure lifted from $\sfB{\setminus}\{0\}$ by the projection
$\piup:\tilde{\sfB}\,{\to}\,\sfB$. On the boundary $\partial(\tilde{\sfB})$ 
the complex bundle $\sfT^{1,0}\tilde{\sfB}$ restricts to a subbundle of the complexification $\C\!\sfT\partial(\tilde{\sfB})\,
{\simeq}\,\C\!\sfT\sfS^{2n-1}$ of the tangent boundle of~$\partial(\tilde{\sfB})$.
\par\smallskip

Let $\sfM$ be a complex manifold of complex dimension $n$. Fix a  point 
$\sfp_{0}$ of $\sfM$ and consider the
polar blow-up $\tilde{\sfM}$ of $\sfM$ at $\sfp_{0}$. Having fixed an open neighbourhood $U$ of $\sfp_{0}$
biholomorphic to the open ball $\sfB$ of $\C^{n}$ by a holomorphic coordinate patch centered at $\pct_{0}$,
we can identify the polar blow-up $\tilde{\sfM}$ of $\sfM$ at $\sfp_{0}$ with the smooth manifold with smooth 
boundary obtained by gluing $\tilde{\sfB}$ and $\sfM{\setminus}\{\sfp_{0}\}$ by using the coordinate patch. 
\par\smallskip
Clearly the discussion above applies to the case of polar blow-ups at interior points of
complex manifolds with $\Ci$-smooth generalised boundaries. Thus we can state:
\begin{thm}
 Let $\sfM$ be a smooth complex manifold with
 $\Ci$-smooth generalised boundary, $\sfp_{0}$ an interior point of $\sfM$
 and $\piup\,{:}\,\tilde{\sfM}\,{\to}\,\sfM$ its polar blow-up at $\sfp_{0}$.
Then $\tilde{\sfM}$ is a complex manifold with  a nonempty  $\Ci$-smooth generalised boundary and
$\piup^{-1}(\sfp_{0})$ is a compact connected component of $\partial(\tilde{\sfM})$, 
diffeomotphic to $\sfS^{{2n-1}}$, 
all points of which are $CR$-singular.
\qed
\end{thm}

\bibliographystyle{amsplain}
\renewcommand{\MR}[1]{}
\bibliography{crres}

\end{document}